\documentclass[12pt]{amsart}
\usepackage{amssymb}
\usepackage[a4paper,margin=25mm]{geometry}
\newtheorem{theorem}{Theorem}
\newtheorem{proposition}[theorem]{Proposition}
\theoremstyle{remark}
\newtheorem*{remark}{Remark}
\newcommand{\R}{\mathbb R}

\title{The dimension of optimal motions of a segment}
\author{Dragomir Grozev}

\address{Institute of Mathematics and Informatics, Bulgarian Academy
of Sciences, Acad. G. Bonchev 8, 1113 Sofia, Bulgaria}
\email{drago.grozev@gmail.com}

\author{Nikolai Nikolov}

\address{Institute of Mathematics and Informatics, Bulgarian Academy
of Sciences, Acad. G. Bonchev 8, 1113 Sofia, Bulgaria
\vspace{1mm}
\newline Faculty of Information Sciences,
State University of Library Studies and Information Technologies,
Shipchenski prohod 69A, 1574 Sofia, Bulgaria}
\email{nik@math.bas.bg}

\thanks{The second named author was partially supported by the Bulgarian
National Science Fund, Ministry of Education and Science of Bulgaria
under contract KP-06-N82/6.}


\begin{document}
\begin{abstract}
We consider Ulam's problem for a unit segment moving between two
prescribed positions in $\R^d$, $d\geq 2$. The aim is to minimize the
total distance travelled by its endpoints. It follows from Dubovitskii's
classification that every optimal motion has dimension at most three.
We give a geometric proof that if the initial and final positions are
coplanar, then every optimal motion is planar. This allows us to
determine the dimension of every optimal motion in terms of the
prescribed positions.
\end{abstract}
\maketitle

\section{Introduction}

In his book \emph{A Collection of Mathematical Problems}, Ulam~\cite{Ulam}
posed the following problem. Given two positions $A_0B_0$ and $A_1B_1$
of an oriented unit segment in $\R^d$, $d\geq 2$, find a continuous rigid
motion transforming $A_0B_0$ into $A_1B_1$ such that the sum of the lengths of the trajectories traced by its endpoints is minimal.

More precisely, let $A(t)$ and $B(t)$, $t\in[0,1]$, be continuous curves
satisfying $A(i)=A_i$, $B(i)=B_i$, $i=0,1$, and $|A(t)B(t)|=1$,
$t\in[0,1]$. The length of the motion is defined by
$L=\operatorname{length}(A)+\operatorname{length}(B)$.
A motion of minimum length will be called optimal.

The planar problem was solved by Gurevich~\cite{Gu}, while
Dubovitskii~\cite{D} treated the problem in arbitrary dimension using the
maximum principle. Later, Icking, Rote, Welzl and Yap~\cite{IRWY} gave an
elementary geometric solution of the planar problem based on Cauchy's surface area formula.

In this paper, we investigate the dimension of optimal motions. By the
\emph{dimension of a motion} we mean the dimension of the affine hull of the union of the trajectories of its endpoints.

It follows from Dubovitskii's classification~\cite{D} that every optimal
motion has dimension at most three. Let
$E=\operatorname{aff}\{A_0,B_0,A_1,B_1\}$, $r=\dim E$.
Clearly, $1\leq r\leq 3$. If $r=3$, then every optimal motion has
dimension three and lies entirely in $E$. It remains to determine the
dimension of optimal motions when $r\leq 2$.

The purpose of this paper is to establish the following result.

\begin{theorem}\label{thm:main}
If $r=2$, every optimal motion has dimension two. If $r=1$, every optimal
motion has dimension one when the segments are equally oriented and
dimension two when they are oppositely oriented.
\end{theorem}

Thus, the dimension of an optimal motion coincides with the dimension of
the affine hull of the prescribed segments, except when the segments are
collinear and oppositely oriented.

\begin{remark}
In the classification of~\cite{D}, motions of types $A$ and $B$ are
planar, and those of type $C_2(a)$ lie in $E$. Thus, the essential point
of Theorem~\ref{thm:main} is that nonplanar motions of types $C_1$ and
$C_2(b)$ cannot be optimal when the prescribed positions are coplanar.
\end{remark}

Our proof makes use of the geometric constructions of Icking, Rote, Welzl
and Yap~\cite{IRWY}, which allow us to reduce the problem to the case of
two antiparallel segments. A further reduction, based on their doubling
argument, leads to the special configuration in which the four endpoints
form a rectangle.

The key step is the following proposition.

\begin{proposition}\label{prop:rectangle}
Let $A_0B_0$ and $A_1B_1$ be two antiparallel unit segments in $\R^d$,
$d\geq 2$, whose endpoints are the vertices of a rectangle, and let
$a\geq 1$ be the distance between their supporting lines. Then, for any
continuous rigid motion transforming $A_0B_0$ into $A_1B_1$, we have
\begin{equation}\label{eq:bound}
 L\geq 2\left(\sqrt{a^2-1}+\arcsin\frac{1}{a}\right).
\end{equation}
Equality is attained, and every motion attaining equality lies in the
plane of the rectangle.
\end{proposition}

For planar motions, the minimum length in
Proposition~\ref{prop:rectangle} is already known
from~\cite[Theorem~4]{IRWY}. We establish the same lower bound for arbitrary
spatial motions and show that equality forces the motion to be planar.

\section{Proofs}

We may assume that $L$ is finite and, after reparametrization, that $A$
and $B$ are Lipschitz continuous. For antiparallel positions, $u=B-A$
joins antipodal points on the unit sphere, so
\begin{equation}\label{eq:pi}
 L\ge\int_0^1|\dot u|\,dt\ge\pi.
\end{equation}
If $L=\pi$, then $u$ traces a great semicircle in a two-dimensional
linear subspace $V$. Equality in $|\dot A|+|\dot B|\ge|\dot B-\dot A|$
forces both velocities to be scalar multiples of $\dot u$ almost
everywhere. Hence the motion lies in the affine plane $A_0+V$.

\begin{proof}[\normalfont\bfseries Proof of Theorem~\ref{thm:main}]
Suppose first that $r=1$. If the two segments are equally oriented,
translation along $E$ attains the lower bound $L\geq |A_0A_1|+|B_0B_1|$.
Hence every optimal motion lies in $E$. If the segments are oppositely
oriented, the motion necessarily has dimension at least two, since a
segment cannot reverse its orientation while remaining on a line.

It therefore suffices to prove that every optimal motion between two
coplanar positions is planar.

Let $P_0=A_0B_0$ and $P_1=A_1B_1$ be two positions of the segment lying
in a plane $\Pi$. If a motion is possible in which the endpoints move
monotonically along $A_0A_1$ and $B_0B_1$, respectively, then the
assertion follows immediately from the triangle inequality.

Otherwise, we claim that there exists a position $P_2$ in $\Pi$,
antiparallel to $P_0$, such that some optimal planar motion from $P_0$ to
$P_2$ passes through $P_1$.

Indeed, if $|A_0B_1|\le 1$, $|A_1B_0|\le 1$, the construction in the proof
of Theorem~3 of~\cite{IRWY} consists of rotations about the endpoints in
the same sense through a total angle of at most $\pi$. Continuing the last
rotation until the total angle is $\pi$, we obtain a motion of length
$\pi$, which is optimal by \eqref{eq:pi}. We recall that the
length of a motion in~\cite{IRWY} is defined as half of the sum of the
lengths of the trajectories of its endpoints.

In the remaining cases, as follows from the proofs of Theorem~5 and
Corollary~4 of~\cite{IRWY}, an optimal planar motion from $P_0$ to $P_1$
can be embedded in the doubling of an optimal planar motion between two
antiparallel positions. Since the segment turns monotonically through an
angle of at most $\pi$ from $P_0$ to $P_1$~\cite[Lemmas~2 and~3]{IRWY}, we may continue this motion until the segment becomes antiparallel to $P_0$.
The resulting motion has the same length and midpoint
displacement as the motion being doubled and is therefore
optimal in the plane by~\cite[Theorem~4]{IRWY}.

It therefore suffices to show that, for two antiparallel positions, the
minimum length of a planar motion is also the minimum length of a motion
in $\R^d$, and that every motion attaining this minimum is planar.
Indeed, replacing the part of the above motion from $P_0$ to $P_1$ by an
arbitrary optimal motion in $\R^d$ cannot increase its length. Hence the
resulting motion from $P_0$ to $P_2$ is optimal and therefore planar. In
particular, so is the motion from $P_0$ to $P_1$.

Suppose now that $A_0B_0$ and $A_1B_1$ are antiparallel and put
$a:=|A_0B_1|=|A_1B_0|$, which is also the distance between the midpoints of
the two segments. If $a\le 1$, then, by Theorem~3 of~\cite{IRWY}, there
exists a planar motion of length $\pi$, and the assertion follows from the
observation after \eqref{eq:pi}.

Let $a>1$. Following the doubling argument in the proof of
Theorem~4 of~\cite{IRWY}, we extend the motion periodically, up to
translation by $\overrightarrow{A_0B_1}$ and interchange of the
endpoints. Since the segment reverses its direction, we may choose as the
initial instant one at which it is perpendicular to
$\overrightarrow{A_0B_1}$. The resulting motion has the same length as
the original one, and its initial and final positions form a rectangle.
This change of the initial instant preserves planarity, since the plane
of the rectangle contains the direction of $\overrightarrow{A_0B_1}$.

By Proposition~\ref{prop:rectangle}, we have \eqref{eq:bound}, with
equality only for a planar motion. On the other hand, by Theorem~4
of~\cite{IRWY}, the right-hand side of \eqref{eq:bound} is precisely the
minimum length of a planar motion between the original antiparallel
positions. This completes the proof.
\end{proof}

\begin{proof}[\normalfont\bfseries Proof of
Proposition~\ref{prop:rectangle}]
Choose an orthonormal coordinate system such that
\[
\begin{aligned}
 A_0&=(0,0,0,\ldots,0),&\qquad B_0&=(0,1,0,\ldots,0),\\
 A_1&=(a,1,0,\ldots,0),&\qquad B_1&=(a,0,0,\ldots,0).
\end{aligned}
\]
Let $A(t)$ and $B(t)$, $t\in[0,1]$, be the trajectories of the endpoints of
the moving segment, and set $u(t):=B(t)-A(t)$. Denote by $A_x,A_y$ and
$B_x,B_y$ the first two coordinates of $A$ and $B$, respectively.

Fix an arbitrary $\alpha\in[0,\pi/2]$. We divide the motion into three
phases, as described below. Denote by $L_i$ the sum of the lengths of the
trajectories of the two endpoints during the $i$-th phase, and by $D_i$
the sum of their signed displacements along the $Ox$-axis during that
phase, $i=1,2,3$. Clearly, $L=L_1+L_2+L_3$, $D_1+D_2+D_3=2a$.

\emph{First phase.}
Let $\varphi(t)$ denote the angle between the positive $Oy$-axis and the
vector $\overrightarrow{AB}$, and let $t_1$ be the first instant at which
$\varphi(t_1)=\alpha$. Thus, $0\le\varphi(t)\le\alpha$,
$t\in[0,t_1]$.

Set $x:=A_x+B_x$ and $y:=B_y-A_y=\cos\varphi$. By orthogonal projection
and the triangle inequality,
\begin{equation}\label{eq:chain}
\begin{aligned}
 |\dot A|+|\dot B|
 &\ge \sqrt{\dot A_x^2+\dot A_y^2}+\sqrt{\dot B_x^2+\dot B_y^2}
 \ge \sqrt{\dot x^2+\dot y^2}\\
 &\ge \dot x\cos\varphi-\dot y\sin\varphi
 =\dot\varphi+\cos\varphi\,(\dot x-\cos\varphi\,\dot\varphi).
\end{aligned}
\end{equation}
Consequently,
\begin{equation}\label{eq:pointwise}
 |\dot A|+|\dot B|
 \ge \dot\varphi+\cos\alpha(\dot x-\cos\varphi\,\dot\varphi).
\end{equation}
Indeed, if the expression in parentheses is nonnegative, the last
inequality follows from $\cos\varphi\ge\cos\alpha$, and otherwise it
follows from $|\dot A|+|\dot B|\ge|\dot u|\ge|\dot\varphi|$.

Integrating over $[0,t_1]$ and recalling that $x(t_1)-x(0)=D_1$, we
obtain
\begin{equation}\label{eq:first}
 L_1\ge\alpha+D_1\cos\alpha-\sin\alpha\cos\alpha.
\end{equation}

\emph{Second phase.}
Let $t_2$ be the last instant at which $\varphi(t_2)=\pi-\alpha$. Since
$y(t_1)=-y(t_2)=\cos\alpha$, the preceding projection estimate
and the Cauchy--Schwarz inequality give
\begin{equation}\label{eq:second}
\begin{aligned}
 L_2
 &\ge\int_{t_1}^{t_2}\sqrt{\dot x^2+\dot y^2}\,dt\\
 &\ge\sqrt{(x(t_2)-x(t_1))^2+(y(t_2)-y(t_1))^2}\\
 &=\sqrt{D_2^2+4\cos^2\alpha}
 \ge D_2\cos\alpha+2\sin\alpha\cos\alpha.
\end{aligned}
\end{equation}

\emph{Third phase.}
In the same way as in the first phase we obtain
\begin{equation}\label{eq:third}
 L_3\ge\alpha+D_3\cos\alpha-\sin\alpha\cos\alpha.
\end{equation}

Adding \eqref{eq:first}, \eqref{eq:second} and \eqref{eq:third} gives
$L\ge 2\alpha+2a\cos\alpha$ for every $\alpha\in[0,\pi/2]$. Thus
\[
 L\ge\max_{0\le\alpha\le\pi/2}(2\alpha+2a\cos\alpha)
 =2\left(\sqrt{a^2-1}+\arcsin\frac{1}{a}\right),
\]
where the maximum is attained at $\alpha=\arcsin(1/a)$.

We now show that equality can be attained only by a motion in the plane of
the rectangle. Suppose, to the contrary, that equality is attained by a
motion which does not lie in this plane. By the observation after
\eqref{eq:pi}, we have $L>\pi$. Consequently, the maximum of
$2\alpha+2a\cos\alpha$ is attained at some $\alpha<\pi/2$, and we fix this
$\alpha$ in the above argument.

Since $\cos\alpha>0$, strict inequality in the first estimate in
\eqref{eq:chain} would imply strict inequality in the final pointwise
estimate \eqref{eq:pointwise} for the first phase, as is readily seen from
the two cases considered above. The same applies to the third phase and,
immediately, to the second phase. Thus, equality holds in the first
estimate in \eqref{eq:chain} almost everywhere throughout the motion.

Consequently, both velocity vectors are parallel to the $Oxy$-plane
almost everywhere. Since both endpoints initially lie in this plane, the
entire motion lies in it, a contradiction.

Finally, it follows from~\cite[Theorem~4]{IRWY} that equality is attained
by a motion in the plane of the rectangle.
\end{proof}

\end{document}